\documentclass[10pt]{article}
\usepackage[paperheight=29.7cm, paperwidth=21cm]{geometry}
\usepackage[T2A,T1]{fontenc}
\usepackage[utf8]{inputenc}
\usepackage{amsmath}
\usepackage{amsthm}
\newtheorem{lemma}{Lemma}
\newtheorem{theorem}{Theorem}
\newtheorem{definition}{Definition}
\newtheorem{corollary}{Corollary}
\newtheorem{remark}{Remark}
\usepackage{amssymb}
\usepackage{graphicx}
\usepackage{authblk} 
\begin{document}
\title{\textbf{Boundedness of the discrete Ahlfors-Beurling transform on discrete weighted Morrey space }}
\date{November 27, 2026}
\author{ Amil Jabiyev}
\maketitle
\begin{center}
{Research Group in Mathematical Sciences, Azerbaijan State Oil and Industry University, Baku, Azerbaijan}\\
\vspace{1mm}
E-mail: amilcbiyev23@gmail.com 
\end{center}
\begin{abstract} The Ahlfors-Beurling transform is an important operator in complex analysis, with applications to quasiconformal mappings and the Beltrami equation. It has been studied on various function spaces, including Lebesgue, Morrey, Sobolev, and Besov spaces. When approximating singular integral transforms, it is necessary to study the properties of discrete analogs of these transforms. This motivates the study of the discrete analog of the Ahlfors-Beurling transform on various spaces. Discrete Ahlfors-Beurling transform has been studied on discrete Morrey, discrete Lebesgue, and discrete weighted Lebesgue spaces. In this paper, we study its discrete analog on discrete weighted Morrey space. For weights on the discrete Muckenhoupt class, we prove that the series defining the transform converges absolutely at every lattice point for every sequence on the space. We then prove boundedness of the transform on the discrete weighted Morrey space, extending the corresponding result for unweighted discrete Morrey space.
\end{abstract}
\section{Introduction}
The Ahlfors-Beurling transform of a function $f\in L_{p} (\mathbb{C}) , 1\leq p<\infty$ is defined for almost every $z\in \mathbb{C}$ by the principal value integral
\[(Bf)(z)= -\frac{1}{\pi} \lim_{\epsilon \to 0} \int_{ \{\tau\in \mathbb{C} : |z-\tau|\geq \epsilon\}} \frac{f(\tau)}{(z-\tau)^2} d\mu(\tau) \]
where $\mu$ stands for the Lebesgue measure. The Ahlfors-Beurling transform is one of the important operators in complex analysis. Bounds and structural properties of the Ahlfors–Beurling transform are important in the study of quasiconformal mappings and the Beltrami equation (see \cite{ahlfors,astala,cruz1}). In particular, this transform has been used to study Beltrami equations whose coefficients may have jump discontinuities (see \cite{mateu}). 

From the theory of singular integrals \cite{calderon,stein}, it is known that the Ahlfors-Beurling transform is a bounded operator in the space $L_{p} , 1<p<\infty$, that is, if $f\in L_{p}(\mathbb{C})$, then $Bf \in L_{p}(\mathbb{C})$ and 
\[ \| Bf\|_{L_{p}} \leq C_{p} \cdot \| f\|_{L_{p}}. \]
In the case $f\in L_{1}(\mathbb{C})$, only the weak inequality holds:
\[ \mu \{ z\in \mathbb{C} : |(Bf)(z)|> \lambda\} \leq \frac{C_{1}}{\lambda} \cdot \|f\|_{L_1}. \]
$C_{p}$, $C_{1}$ are constants independent of $f$.

In \cite{aliev1,banu,cruz2,doubt,drag,grafakos,kwok,komori,prat,tolsa,vasin}, the boundedness of the Ahlfors-Beurling transform in other function spaces (in the spaces of Sobolev, Besov, Campanato, Morrey, weighted Lebesgue, weighted Morrey etc.) was studied. When approximating singular integral transforms, it is necessary to study the properties of discrete analogs of these transforms (see \cite{a1,a2,a3, kress}). This motivates the study of the discrete analog of the Ahlfors-Beurling transform in various spaces. In \cite{aliev3,aliev2, amil} the boundedness of the discrete Ahlfors-Beurling transform was investigated on discrete Lebesgue spaces, discrete Morrey spaces and discrete weighted Lebesgue spaces. In this paper, we prove that the discrete Ahlfors-Beurling transform is a bounded operator on discrete weighted Morrey spaces.

\section{Definitions and auxiliary lemmas }
Let $w$ be a positive, locally integrable weight on $\mathbb{C}$, where positivity is understood almost everywhere. For $z_0 \in \mathbb{C}$ and $\delta>0$, set
\[P(z_0,\delta)=\{ z\in \mathbb{C} : -\delta \leq  \Re(z-z_0)<\delta , -\delta \leq  \Im(z-z_0)<\delta \},\]
\[ O(z_0,\delta)=\{ z\in \mathbb{C} : |z-z_0|\le \delta \} .\]
For a measurable set $E\subset \mathbb{C}$, define
\[ w(E)=\int_{E} {w(z)d\mu(z)}. \]
\begin{definition} 
(see \cite{komori}) The weighted Morrey space $M_{\lambda,p,w} := M_{\lambda,p,w} (\mathbb{C}) , 1\leq p<\infty$, $ \lambda\in (0,\frac{1}{p})$ consists of all measurable functions for which the following norm is finite
\[ \|f\|_{M_{\lambda,p,w}} = \sup_{P}\frac{1}{w(P)^\lambda}\left( \int_{P} |f(z)|^p  w(z) d\mu(z) \right)^\frac{1}{p}\]
and the supremum is taken over all axis-parallel squares $P\subset \mathbb{C}$.
\end{definition} 
\begin{remark} (see \cite{Adams})
    If \( w(z) \equiv 1 \), then \( M_{\lambda,p,w} (\mathbb{C}) = M_{\lambda,p} (\mathbb{C}) \), which is the classical Morrey space.
\end{remark}
For $t >0$, let $tP$ denote the concentric square whose side length is $t$ times that of $P$. Define $tO$ analogously using the radius. 
\begin{definition}
 (see \cite{grafakos}) If there exists a constant $D>0$ such that for any square $P \subset \mathbb{C}$ we have
\[ w(2P) \leq D w(P), \]
then we say that $w$ satisfies the doubling condition and we write $w\in {\Delta_2}$. 
\end{definition}

\begin{definition}
(see \cite{hunt}) A weight function $w$ is in the Muckenhoupt class $A_{p}$ with $1<p< \infty$ if there exists $C>0$ such that for any square $P \subset \mathbb{C}$
\begin{equation}\label{1}
 \left( \frac{1}{\mu(P)} \int_{P} w(z)d\mu(z) \right) \left( \frac{1}{\mu(P)} \int_{P} w(z)^{-\frac{1}{p-1}}d\mu(z) \right)^{p-1} \leq C, 
 \end{equation}
and the infimum of $C$ satisfying the inequality (\ref{1}) is denoted by $[w]_{A_{p}}$. We define $$A_{\infty}=\bigcup_{1<p<\infty} A_{p}.$$    
\end{definition}

\begin{lemma}
(see \cite{grafakos}) If $w\in A_p$ for some $1< p<\infty$ , then $w\in \Delta_2$.   
\end{lemma}

\begin{lemma}
  (see \cite{komori})  If $w \in \Delta_2$, then there exists a constant $D_1 >1$ such that for any square $P$
\[ w(2P)\geq D_1 w(P). \] 
\end{lemma}
Let $\mathbb{Z_{C}}=\mathbb{Z}+i\mathbb{Z} $ where $\mathbb{Z}$ is the set of integers and $\mathbb{N}$ be the set of positive integers. Write $||z|| := \max \{ |\Re(z)|, |\Im(z)|\} $. For any $m\in \mathbb{Z_{C}}$ and $n\in \mathbb{N}\cup \{0\}$, set $S_{m,n}=\{ k\in \mathbb{Z_{C}} : ||k-m||\leq n \}$. Following standard conventions, we denote the cardinality of a set $S$ by $|S|$. Then we have $ |S_{m,n}|= (2n+1)^2$.

A discrete weight $w$ on $\mathbb{Z_{C}}$ is a sequence $w=\{w_{k}\}_{k\in \mathbb{Z_{C}}}$ of positive real numbers.
\begin{definition}
 (see \cite{Hao1})  We define discrete weighted Morrey spaces $m_{\lambda,p,w}:=m_{\lambda,p,w}(\mathbb{Z_{C}}), 1\leq p < \infty$, $\lambda\in (0,\frac{1}{p})$ as the class of sequences $h=\{h_{n}\}_{n\in \mathbb{Z_{C}}}$ satisfying the condition
\[ ||h||_{m_{\lambda,p,w}} =\sup_{m\in \mathbb{Z}_{\mathbb{C}}} \sup_{n\in \mathbb{N}\cup \{0\} }  \frac{ \left(\sum_{k\in S_{m,n}} |h_{k}|^p w_{k}\right)^\frac{1}{p} }{\left(\sum_{k\in S_{m,n}} w_{k}\right)^{\lambda}}<\infty .\]
\end{definition}
\begin{remark} (see \cite{Gun1})
    If $w\equiv 1$, then $m_{\lambda,p,w} = m_{\lambda,p}$, which is the discrete Morrey space.
\end{remark}
\begin{definition}
  (see \cite{Hao1,hunt})  A discrete weight $w=\{w_k\}_{k\in \mathbb{Z_{C}}}$ belongs to $\tilde{A}_p$ for $1<p<\infty$ if it satisfies the following condition:
\[ [w]_{\tilde{A_{p}}} := \sup_{m\in \mathbb{Z_{C}}} \sup_{n\in \mathbb{N}\cup \{0\} }  \frac{(\sum_{k\in S_{m,n}} w_{k}) (\sum_{k\in S_{m,n}} w_{k}^{-\frac{1}{p-1}})^{p-1}}{(2n+1)^{2p}} <\infty. \] 
\end{definition}
For any real number $x$, let $[x]$ be the greatest integer less than or equal to $x$.
\begin{definition}
    If there exists $d>0$ such that for any $m \in \mathbb{Z_{C}}$ and $\delta>0$
 \begin{equation*}  
\sum_{k\in S_{m,[2\delta]} } w_{k} \leq d \sum_{k\in S_{m,[\delta]} } w_{k},
\end{equation*} 
holds, then we say that the discrete weight $w=\{w_k\}_{k\in \mathbb{Z_{C}}}$ satisfies the doubling condition, and we write $w \in \tilde{\Delta_{2}}$.
\end{definition}
\begin{lemma}
    If $\{w_{k}\} _{k\in \mathbb{Z_{C}}} \in \tilde{\Delta_{2}}$ , then there exists $d_1 > 1$ such that, for any $m\in \mathbb{Z_{C}}$ and $n\in \mathbb{N}\cup \{0\}$:
\[ \sum_{k\in S_{m,2n+1}} w_{k} \geq d_{1} \sum_{k\in S_{m,n}} w_{k}. \]
\end{lemma}
 \begin{proof} To prove the lemma, we define the function $w(z)=w_k$ for $z \in P(k,\frac{1}{2})$, $k \in \mathbb{Z_{C}}$. Then for any $k \in \mathbb{Z_{C}}$ we have $w_k =\int_{P(k,\frac{1}{2})} w(z)d\mu(z)$. Let $\{w_k\}_{k\in \mathbb{Z_{C}} }\in \tilde{\Delta}_{2}$. Let us prove $w \in \Delta_2$. To prove this, fix a square $P=P(b,\delta)$. Let $k=k_1 + ik_2$ where $k_1=[\Re(b)+\frac{1}{2}]$ and $k_2=[\Im(b)+\frac{1}{2}]$. Then by definition $w(b)=w_k$. If $\delta <2$, then it follows from $\{w_k\}_{k\in \mathbb{Z_{C}} }\in \tilde{\Delta}_{2}$ and
\[ \int_{P(b,\delta)}w(z)d\mu(z)\ge \int_{P(b,\delta)\cap P(k,\frac{1}{2}) }w(z)d\mu(z)=\]
\[w_k \cdot \mu\left(P(b,\delta)\cap P(k,\frac{1}{2})\right)>w_k \cdot \frac{\delta^2}{4} \]
that
\[w(2P)=\int_{P(b,2\delta)}w(z)d\mu(z) \leq 16\delta^2 \sum_{m\in S_{k,4}} w_{m} \leq\]
\[16\delta^2 d^3 w_{k}<64 d^3 w(P) \]
If $\delta \in [r, r+1)$ for some $r \in\{ \tau\in \mathbb{N}: \tau \ge 2 \}$, then
\[ w(2P)=\int_{P(b,2\delta)}w(z)d\mu(z) \leq \sum_{m\in S_{k,2r+2} } w_{m}  \leq d^3 \sum_{m\in S_{k, [\frac{r+1}{4}]} } w_{m} \leq \]
\[d^3 \sum_{m\in S_{k, [\frac{r}{2}]} } w_{m} \le d^3 \int_{P(b,\delta)} w(z) d\mu(z) =d^3 w(P). \] Therefore, $w \in \Delta_2$. Then it follows from Lemma 2 that there exists a constant $D_{1}>1$ such that for any square $P$
\[ w(2P)\geq D_1 w(P).\]
If we take $P=P(m,n+\frac{1}{2})$ , then we have 
\[ D_{1}\sum_{k\in S_{m,n}} w_{k} = D_{1} \int_{P(m,n+\frac{1}{2})} w(z)d\mu(z) \leq \]
\[\int_{P(m,2n+1)} w(z)d\mu(z) \leq \sum_{k\in S_{m,2n+1}} w_{k}. \]
\end{proof}

\begin{lemma}
    If $\{ w_{k}\}_{k\in \mathbb{Z_{C}}}\in \tilde{A_{p}} $ , for some $1< p < \infty $ , then $\{w_{k}\} _{k\in \mathbb{Z_{C}}} \in \tilde{\Delta_{2}}$.
\end{lemma}
\begin{proof}
For any sequence $ \{b_{k}\}_{k\in \mathbb{Z_{C}}} $ and any $\delta>0$, applying Hölder's inequality, we obtain
\[ \left(\sum_{k\in S_{m,[\delta]} } |b_{k}|\right)^p = \left(\sum_{ k\in S_{m,[\delta]} } |b_{k}| w_{k}^\frac{1}{p} w_{k}^{-\frac{1}{p}}\right)^p \leq \]
\[\left(\sum_{ k\in S_{m,[\delta]}} |b_{k}|^p w_{k}\right)\left(\sum_{ k\in S_{m,[\delta]} } w_{k}^{-\frac{1}{p-1}}\right)^{p-1}. \]
From condition $\{ w_{k}\}\in \tilde{A_{p}}$, we get
\begin{equation} \label{2}
 \left(\sum_{ k\in S_{m,[\delta]} } |b_{k}|\right)^p \leq \frac{\left(\sum_{ k\in S_{m,[\delta]} } |b_{k}|^p w_{k}\right) \cdot [w]_{\tilde{A_{p}}}\cdot |S_{m,[\delta]}|^{p}}{\left(\sum_{ k\in S_{m,[\delta]} } w_{k} \right) }. \
\end{equation} 
Replacing $\delta$ by $2\delta$ in (\ref{2}), setting $b_k=1$ for $k\in S_{m,[\delta]}$ and $b_k=0$ elsewhere, we get 
\[ (2[\delta]+1)^{2p} \leq \frac{\left(\sum_{ k\in S_{m,[\delta]} } w_{k}\right) \cdot [w]_{\tilde{A_{p}}} \cdot(2[2\delta]+1)^{2p}}{\left(\sum_{ k\in S_{m,[2\delta]} } w_{k} \right) }. \]
From the definition $[\delta]$, we get $[\delta+n]=n+[\delta]$ for any $n\in \mathbb{Z}$ and $0\le \delta-[\delta]<1$. Then 
\[ [2\delta]=[2[\delta]+2(\delta-[\delta])]=2[\delta]+[2(\delta-[\delta])]\le 2[\delta]+1 .\]
Therefore,
\[ \sum_{ k\in S_{m,[2\delta]} } w_{k} \le 9^p\cdot [w]_{\tilde{A_{p}}} \cdot \sum_{ k\in S_{m,[\delta]} } w_{k}.  \]
\end{proof}
\begin{corollary} If $\{w_k\}_{k\in \mathbb{Z_{C}}} \in \tilde{A}_p$ for some $1 < p < \infty$, then there exists $d_1 >1$ such that for any $n \in \mathbb{Z_{C}}$ and $i \in \mathbb{N}\cup \{0\}$
\[ \sum_{k\in S_{n,2^i-1}} w_k \ge d_1^{i} \cdot w_n. \] 
\end{corollary}
\section{Boundedness of the discrete Ahlfors-Beurling transform on discrete weighted Morrey Spaces}
For $1 < p < \infty$, let $h=\{h_{n}\}_{n\in \mathbb{Z_{C}}} \in l_{p}$. The discrete Ahlfors-Beurling transform of $h$ is the sequence $B_d (h)=\{ (B_d h)_{n}\} _{n\in \mathbb{Z_{C}}}$ where 
\begin{equation} \label{2.7}
 (B_d h)_{n} = \sum _{{m\in \mathbb{Z_{C}}} \atop m\neq n} \frac{h_{m}}{(n-m)^2} , \quad n\in \mathbb{Z_{C}}. 
 \end{equation}
Note that if $h\in l_{p}, 1< p <\infty$, then from Hölder's inequality it follows that the series $\sum _{{m\in \mathbb{Z_{C}}} \atop m\neq n} \frac{h_{m}}{(n-m)^2}$ converges absolutely and therefore the Ahlfors-Beurling transform of the sequence $h$ exists. In \cite{calderon} A.P. Calderon and A. Zygmund noted that the discrete Ahlfors-Beurling transform is of special interest among discrete analogs of singular integrals. The authors also noted that the discrete analogs of singular integrals, including the discrete Ahlfors-Beurling transform, are bounded on discrete Lebesgue space $l_{p}$ for $1<p<\infty$. In \cite{aliev2} the boundedness of the discrete Ahlfors-Beurling transform was studied on discrete Morrey spaces. In this section, we study the boundedness of the discrete Ahlfors-Beurling transform on discrete weighted Morrey spaces.

\begin{theorem} Let $1< p<\infty$, $0< \lambda < \frac{1}{p}$. If $\{w_k\}_{k\in \mathbb{Z_{C}}} \in \tilde{A}_p$, then for all $h=\{h_m\}_{m \in \mathbb{Z_{C}}} \in m_{\lambda,p,w}$ the sequence $B_d (h) = \{(B_d h)_n\}_{n \in \mathbb{Z_{C}}}$ is well defined.
\end{theorem}
\begin{proof} Let $h=\{h_n\}_{n\in \mathbb{Z_{C}}} \in m_{\lambda,p,w}$, $1<p<\infty$ , $0<\lambda<\frac{1}{p}$. From $\{w_k\}_{k\in \mathbb{Z_{C}}} \in \tilde{A}_p$, we obtain for any $N\in\mathbb{N}$ :
\begingroup
\allowdisplaybreaks
\begin{align*}
&\sum_{\substack{m\in \mathbb{Z_{C}},\ m\neq n \\ ||m-n||\le N}} \frac{|h_{m}|}{|n-m|^2} \le \sum_{i=1}^{\infty} \sum_{2^{i-1} \leq ||n-m||<2^i} \frac{|h_{m}|}{|n-m|^2}\le \\
&\sum_{i=1}^{\infty} \sum_{2^{i-1} \leq ||n-m||<2^i} \frac{|h_{m}|}{||n-m||^2} \le \sum_{i=1}^{\infty} \frac{1}{4^{i-1}} \sum_{||n-m||<2^i} |h_{m}| \leq \\
&  \sum_{i=1}^{\infty} \frac{1}{4^{i-1}} \left(\sum_{||n-m||<2^i} |h_{m}|^p w_{m}\right)^\frac{1}{p} \cdot \left(\sum_{||n-m||<2^i} w_{m}^{-\frac{1}{p-1}}\right)^\frac{p-1}{p} \leq \\
& \sum_{i=1}^{\infty} \left( \frac{ [w]_{\tilde{A_{p}}}^\frac{1}{p} \cdot (2^{i+1} -1)^2 }{ 4^{i-1} \left(\sum_{||n-m||<2^i} w_{m}\right)^{\frac{1}{p} -\lambda}} \cdot \frac{ \left(\sum_{||n-m||<2^i} |h_{m}|^p w_{m}\right)^\frac{1}{p} }{ \left(\sum_{||n-m||<2^i} w_{m}\right)^\lambda} \right) \leq \\
& 16 \cdot [w]^{\frac{1}{p}}_{\tilde{A_{p}}} \cdot ||h||_{m_{\lambda,p,w}} \cdot \sum_{i=1}^{\infty} \frac{1}{ \left(\sum_{||n-m||<2^i} w_{m}\right)^{\frac{1}{p} -\lambda} }. 
\end{align*}
\endgroup
Using Corollary 1, we get
\[ \sum_{\substack{m\in \mathbb{Z_{C}},\ m\neq n \\ ||m-n||\le N}} \frac{|h_{m}|}{|n-m|^2} \le 16 \cdot [w]^{\frac{1}{p}}_{\tilde{A_{p}}} \cdot \frac{1}{w_n^{ \frac{1}{p}-\lambda} \cdot (d_1^{\frac{1}{p}-\lambda}-1) } \cdot ||h||_{m_{\lambda,p,w}} \]
Taking the limit as $N\to \infty$, we obtain
\[ \sum _{\substack{m\in \mathbb{Z_{C}} \\ m\neq n}} \frac{|h_{m}|}{|n-m|^2} \leq 16 \cdot [w]^{\frac{1}{p}}_{\tilde{A_{p}}} \cdot \frac{1}{w_n^{ \frac{1}{p}-\lambda} \cdot (d_1^{\frac{1}{p}-\lambda}-1) } \cdot ||h||_{m_{\lambda,p,w}} <\infty. \]
Hence, the series (\ref{2.7}) converges absolutely for any $h=\{h_l\}_{l\in \mathbb{Z_{C}}} \in m_{\lambda,p,w}$ and $n\in \mathbb{Z_{C}}$. Therefore, the Ahlfors-Beurling transform of the sequence $h$ is well defined. This completes the proof of Theorem 1.
\end{proof}
\begin{theorem} Let $1< p<\infty$, $0< \lambda < \frac{1}{p}$. If $\{w_k\}_{k\in \mathbb{Z_{C}} } \in \tilde{A}_p$, then there exists a constant $C_{\lambda,p,w} >0$ such that, for every $h=\{h_m\}_{m \in \mathbb{Z_{C}}} \in m_{\lambda,p,w}$, we have $B_d(h)= \{(B_d h)_n\}_{n \in \mathbb{Z_{C}}} \in m_{\lambda,p,w}$ and the following estimate holds:
\[ \|B_d (h)\|_{m_{\lambda,p,w}} \leq C_{\lambda,p,w} \|h\|_{m_{\lambda,p,w}}.\] 
\end{theorem}
\begin{proof} We define $f(z)$ as $4h_k$ for $z\in  P(k,\frac{1}{4})$, $ k\in \mathbb{Z_{C}}$, and $0$ elsewhere, and $w(z)$ as $w_k$ for $z\in { P(k,\frac{1}{2})}$. 
Firstly, let us show that $w\in A_p$. We take any square $P^*:=P(z_0,r_0) \subset \mathbb{C}$. Let $m_1=[\Re(z_0)+\frac{1}{2}]$, $m_2=[\Im(z_0)+\frac{1}{2}]$ and $n=[r_0+1]$. Let $m=m_1 + im_2$ Then we have $P^* \subset P\left(m, n+\frac{1}{2}\right)$. Denote
\[\delta_k=\mu\left(P^* \cap P(k, \frac{1}{2})\right), k \in S_{m, n}, m \in \mathbb{Z_{C}}, n\in \mathbb{N} \cup \{0\},\]
and
\[\delta=\max _{k \in S_{m, n}} \delta_k. \]
From the definition, we get 
\[ \sum_{k\in S_{m,n}} \delta_k= \mu \left( P^* \right) =4r_0 ^2 .\]
Let us prove that
\begin{equation} \label{2.8}
 \frac{\delta \cdot (2n+1)^2}{4r_0 ^2}\le 9. 
\end{equation}
Indeed, if $r_0 <1$, then $n=1$, $\delta\le 4r_0 ^2$ and
\[ \frac{9\delta}{4r_0 ^2}\le 9, \]
if $r_0 \ge 1$, then $\delta\le 1$ and 
\[ \frac{\delta \cdot (2n+1)^2}{4r_0 ^2}\le \frac{(2[r_0]+3)^2}{4r_0 ^2}\le \frac{ 4r_0 ^2+12r_0 + 9}{4r_0 ^2}\le \frac{25}{4}  .\]
It follows from $\{w_k\}_{k\in \mathbb{Z_{C}}}\in \tilde{A}_p$ and (\ref{2.8}) that
\begingroup
\allowdisplaybreaks
\begin{align*}
& \frac{1}{\mu(P^*)^p} \cdot\left(\int_{P^*} w(z) d \mu(z)\right) \left(\int_{P^*} w(z)^{-\frac{1}{p-1}} d \mu(z)\right)^{p-1}=\\
&\frac{1}{\left(\sum_{\|k-m\| \leq n} \delta_k\right)^p} \left(\sum_{\|k-m\| \leq n} \delta_k w_k\right)\left(\sum_{\|k-m\| \leq n} \delta_k w_k^{-\frac{1}{p-1}}\right)^{p-1} \le \\
& \frac{\delta^p}{\left(\sum_{\|k-m\| \leq n} \delta_k\right)^p} \left(\sum_{\|k-m\| \leq n} w_k\right) \left(\sum_{\|k-m\| \leq n} w_k^{-\frac{1}{p-1}}\right)^{p-1} \le \\
&9^p \cdot \frac{\left(\sum_{\|k-m\| \leq n} w_k\right) \left(\sum_{\|k-m\| \leq n} w_k^{-\frac{1}{p-1}}\right)^{p-1}}{(2 n+1)^{2 p}} \leq 9^{p}[w]_{\tilde{A}_p}<\infty. 
\end{align*}
\endgroup
Therefore, $w\in A_p$.

Now, let us show that $f\in M_{\lambda,p,w}$. Take any square $P(z,r)$. Let $k=k_1 +ik_2$ where $k_1=[\Re(z)+\frac{1}{2}]$ and $k_2=[\Im(z)+\frac{1}{2}]$. If $r\in (0,1]$, we obtain
\[ \int_{P(z,r)} w(y)d\mu(y) \ge \int_{P(z,r) \cap P(k, \frac{1}{2})} w(y)d\mu(y) \geq r^2 w_k \]
then, from Lemma 4, we get
\begingroup
\allowdisplaybreaks
\begin{align*}
& \frac{\left(\int_{P(z,r)} |f(y)|^p w(y)d\mu(y)\right)^\frac{1}{p}}{ \left(\int_{P(z,r)} w(y)d\mu(y)\right)^\lambda} \leq \\
&\frac{ 4^{ \frac{1}{p}+1 }  (r^2)^\frac{1}{p} \left(\sum_{m\in S_{k,1}} |h_{m}|^p w_{m}\right)^\frac{1}{p} }{ \left(\sum_{m\in S_{k,1}} w_{m}\right)^\lambda} \cdot \frac{\left(\sum_{m\in S_{k,1}} w_{m}\right)^\lambda }{\left(\int_{P(z,r)} w(y)d\mu(y)\right)^\lambda} \leq \\
& 4^{\frac{1}{p}+1}(r^2)^{\frac{1}{p}-\lambda} \cdot ||h||_{m_{\lambda,p,w}} \cdot \left(\frac{ \sum_{m\in S_{k,1}} w_{m}}{w_{k}}\right)^\lambda \leq \\
&4^{\frac{1}{p}+1} \cdot ||h||_{m_{\lambda,p,w}} \cdot d^\lambda < \infty 
\end{align*}
\endgroup
for some $d>0$. If $r\in (n-1,n]$ for some $n\in \{\xi \in \mathbb{N}: \xi\geq 2 \} $, then Lemma 1 gives 
$$
\begin{aligned}
& \sum_{m\in S_{k,n}} w_{m} = \sum_{m\in S_{k,n}} 4  \int_{P(m,\frac{1}{4})} w(y)d\mu(y) \leq \\
&4  \int_{ P(k,n+\frac{1}{4})} w(y)d\mu(y) \leq  4  \int_{ P(z,3r)} w(y)d\mu(y) \leq \\
& 4D^2 \int_{ P(z,r)} w(y)d\mu(y) 
\end{aligned}
$$
for some $D>0$ . Then
\begingroup
\allowdisplaybreaks
\begin{align*}
& \frac{\left(\int_{P(z,r)} |f(y)|^p w(y)d\mu(y)\right)^\frac{1}{p}}{ \left(\int_{P(z,r)} w(y)d\mu(y)\right)^\lambda} =\\
&\frac{ \left(\int_{P(z,r)} |f(y)|^p w(y)d\mu(y)\right)^\frac{1}{p} }{ \left(\sum_{m\in S_{k,n}} w_{m}\right)^\lambda} \cdot \frac{ \left(\sum_{m\in S_{k,n}} w_{m}\right)^\lambda}{ \left(\int_{P(z,r)} w(y)d\mu(y)\right)^\lambda} \leq \\
& \frac{4 \left( \frac{1}{4} \sum_{m\in S_{k,n}} |h_{m}|^p w_{m}\right)^\frac{1}{p}}{ \left(\sum_{m\in S_{k,n}} w_{m}\right)^\lambda} \cdot (4D^2)^\lambda \leq \\
& 4^{\lambda- \frac{1}{p}+1  } \cdot D^{2\lambda} \cdot ||h||_{m_{\lambda,p,w}} < \infty. 
\end{align*}
\endgroup
Therefore, 
\begin{equation}\label{3}
 \| f \|_{M_{\lambda,p,w}} \leq \max\left\{ 4^{\lambda-\frac{1}{p}+1} D^{2\lambda} ; 4^{\frac{1}{p}+1} d^\lambda \right\} \cdot \| h \|_{m_{\lambda,p,w}}.
 \end{equation}
Define
\[ (Sf)(z) = \sup_{\epsilon>0} \left| \int_{|z-\tau|>\epsilon} \frac{f(\tau)}{(z-\tau)^2}d\mu(\tau) \right| ,\]
\[(Mf)(z)= \sup_{r>0} \frac{1}{\mu(P(z,r))} \int_{P(z,r)} |f(\tau)| d\mu(\tau) \]
For any $z\in P(j,\frac{1}{4})$ with $j\in \mathbb{Z}_{\mathbb{C}}$, we have 
\[ \left| \int_{|z-\tau|>\frac{1}{2}} \frac{f(\tau)}{(z-\tau)^2}d\mu(\tau) - \sum_{k\neq j} \frac{h_{k}}{(j-k)^2} \right|= \]
\[ \left | \int_{ P(j,\frac{1}{4}) \setminus O(z,\frac{1}{2})} \frac{f(\tau)d\mu(\tau)}{(z-\tau)^2} + \sum_{k\neq j} \int_{P(k,\frac{1}{4})}  \left(  \frac{f(\tau)}{(z-\tau)^2} - \frac{f(\tau)}{(j-k)^2} \right) d\mu(\tau) \right | \leq \]
\[ 4|h_{j}|+\sum_{k\neq j} \int_{P(k,\frac{1}{4})} |f(\tau)| \cdot  \left|  \frac{1}{(z-\tau)^2} - \frac{1}{(j-k)^2} \right| d\mu(\tau) .\]
For $\tau\in P(k,\frac{1}{4}), k\neq j$ if $ \frac{1}{2}<|z-\tau|\leq 1$, then $ 1\le|j-k|<2$. Therefore,
\[ \left|  \frac{1}{(z-\tau)^2} - \frac{1}{(j-k)^2} \right|= \frac{ | z-\tau+j-k| \cdot | z-\tau-j+k |}{ |z-\tau|^2 \cdot |j-k|^2}  \leq \]
\[\frac{ ( |z-\tau|+2)\cdot \frac{\sqrt{2}}{2} }{ |z-\tau|^2} < \frac{3\sqrt{2}}{|z-\tau|} \leq \frac{3\sqrt{2}}{|z-\tau|^3} .\]
For $\tau\in P(k,\frac{1}{4}), k\neq j$ if $ |z-\tau|>1 $, then $ |z-\tau|-\frac{\sqrt{2}}{2} \leq |j-k|\leq |z-\tau|+\frac{\sqrt{2}}{2} $. Therefore,
\[ \left|  \frac{1}{(z-\tau)^2} - \frac{1}{(j-k)^2} \right|= \frac{ | z-\tau+j-k| \cdot | z-\tau-j+k |}{ |z-\tau|^2 \cdot |j-k|^2}  \leq  \]
\[\frac{ (2\cdot|z-\tau|+\frac{\sqrt{2}}{2})\cdot \frac{\sqrt{2}}{2}}{ |z-\tau|^2 \cdot (|z-\tau|-\frac{\sqrt{2}}{2} )^2} < \frac{\sqrt{2}+0,5}{1,5 - \sqrt{2}} \cdot \frac{1}{|z-\tau|^3} < \frac{28}{|z-\tau|^3} .\]
Hence, 

\begin{equation*} 
      \left| \int_{|z-\tau|>\frac{1}{2}} \frac{f(\tau)d\mu(\tau)}{(z-\tau)^2} - \sum_{k\neq j} \frac{h_{k}}{(j-k)^2} \right| \le
  \end{equation*}    
  \begin{equation}\label{2.4}
      4|h_{j}| + 28 \int_{|z-\tau|>\frac{1}{2}} \frac{|f(\tau)|d\mu(\tau)}{|z-\tau|^3}  .
\end{equation}
Notice the right-hand side of the inequality (\ref{2.4}). From $\mu(\frac{1}{2}P)=\frac{1}{4} \mu(P)$ and $\frac{1}{2}P(z,\delta) \subset O(z,\delta) \subset \overline{P(z,\delta)}$ where $\overline{P}$ is the closure of $P$, we get
$$
\begin{aligned}
&\int_{|z-\tau|>\frac{1}{2}} \frac{|f(\tau)|}{|z-\tau|^3} d\mu(\tau) =\\
& \frac{12}{7\pi} \int_{|z-\tau|>\frac{1}{2}} |f(\tau)| \left( \int_{|z-\tau|\leq |t| \leq 2|z-\tau|} \frac{1}{|t|^5} d\mu(t) \right) d\mu(\tau)\le \\
&  \frac{12}{7\pi} \int_{\frac{1}{2} <|t|< \infty} \frac{1}{|t|^5} \left( \int_{\frac{|t|}{2} \le|z-\tau|\leq |t|} |f(\tau)| d\mu(\tau) \right) d\mu(t) \leq  \\
& \frac{12}{7\pi} \int_{\frac{1}{2} <|t|< \infty} \frac{\mu(O(z,|t|))}{|t|^5} \left( \frac{1}{\mu(O(z,|t|))}\int_{|z-\tau|\leq |t|} |f(\tau)| d\mu(\tau) \right) d\mu(t) \leq \\
& \frac{12}{7\pi} \int_{\frac{1}{2} <|t|< \infty} \frac{\mu(P(z,|t|))}{|t|^5} \left( \frac{4}{\mu(P(z,|t|))}\int_{ P(z,|t|)} |f(\tau)| d\mu(\tau) \right) d\mu(t) \leq \\
&  \frac{192}{7\pi}  \left( \int_{\frac{1}{2}<|t|<\infty} \frac{1}{|t|^3} d\mu(t) \right) \cdot (Mf)(z)= \frac{768}{7}  (Mf)(z) .
\end{aligned}
$$
On the other hand, for $z\in P(j,\frac{1}{4})$, $j\in \mathbb{Z_{C}}$
$$
\begin{aligned}
 &   (Mf)(z)\ge \frac{1}{\mu\left(P(z,\frac{1}{4})\right)} \int_{P(z,\frac{1}{4})} |f(\tau)|d\mu(\tau)=\\
  &  \frac{1}{\mu \left (P(z,\frac{1}{4})\right)} \int_{P(z,\frac{1}{4}) \cap P(j,\frac{1}{4})} |f(\tau)|d\mu(\tau)\ge\\
& 16\cdot|h_j|\cdot \mu\left(P(z,\frac{1}{4}) \cap P(j,\frac{1}{4})\right)\ge |h_j|.
\end{aligned}
$$
From (\ref{2.4}), we obtain
\begin{equation} \label{2.5}    
 |(B_d h)_{j}| \leq (Sf)(z)+ 3076 (Mf)(z) .
 \end{equation}
Following the proof of Theorem 3.3 in \cite{komori}, we prove the boundedness of the operator $S$ in the space $M_{\lambda,p,w}$. We take any square $P=P\left(z_0, r\right)$ and decompose $f=f_1+f_2$ with $f_1=f  X_{2 P}$.
Set $k=\lambda p\in(0,1)$. By sublinearity of $S$ and convexity of $x\to x^p$ on $[0,\infty)$ for $1<p<\infty$, we obtain
\begingroup
\allowdisplaybreaks
\begin{align*}
& \frac{1}{w\left(P\right)^k} \int_{P}|(S f)(z)|^p w(z) d \mu(z) \le \\
&  \frac{2^{p-1}}{ w\left(P\right)^k } \left\{\int_{P}\left|\left(S f_1\right)(z)\right|^p w(z) d \mu(z)+ \int_{P}\left|\left(S f_2\right)(z)\right|^p w(z) d \mu(z)\right\}= \\
& 2^{p-1} \cdot\left\{I_1+I_2\right\}.
\end{align*}
\endgroup
To estimate $I_1$, we use the boundedness of $S$ on $L_{p, w}(\mathbb{C})$ when $w \in A_p$ (see \cite[Teorem 7.4.6]{grafakos}). By Lemma 1, we obtain
$$
\begin{aligned}
I_1 & =\frac{1}{w\left(P\right)^k}\int_{P}\left|\left(S f_1\right)(z)\right|^p w(z) d \mu(z) \leq \\
&\frac{1}{w\left(P\right)^k} \int_\mathbb{C}\left|\left(S f_1\right)(z)\right|^p w(z) d \mu(z) \le \\
& \frac{1}{w\left(P\right)^k} \cdot\|S\|_{L_{p, w} \rightarrow L_{p, w}}^p \cdot \int_{2 P}|f(z)|^p w(z) d \mu(z) \leq \\
& \frac{1}{w\left(P\right)^k} \cdot\|S\|_{L_{p, w} \rightarrow L_{p, w}}^p \cdot \|f\|_{M_{\lambda, p,w}}^p \cdot w\left(2P\right)^k \le  \\
& \|S\|_{L_{p, w} \rightarrow L_{p, w}}^p \cdot D^{k} \cdot\|f\|_{M_{\lambda, p,w}}^p
\end{aligned}
$$
Hence, we have
$$
\left\|S f_1\right\|_{M_\lambda,p,w } \leq\|S \|_{L_{p,w} \rightarrow L_{p,w}} \cdot D^{\lambda} \cdot \|f\|_{M_{\lambda, p},w}.
$$
To estimate $I_2$, observe that for $z \in P$ and $y \in \mathbb{C} \setminus 2 P$ we have $\left|z_0-y\right|<(1+\sqrt{2})|z-y|$. Thus, we get
$$
\begin{aligned}
& \left|\left(S f_2\right)(z)\right| \leq \int_{\mathbb{C}} \frac{\left|f_2(y)\right|}{|z-y|^2} d \mu(y) \leq \int_{\mathbb{C}\setminus 2P } \frac{|f(y)|}{|z-y|^2} d \mu(y) \le \\
& (3+2\sqrt{2}) \int_{\mathbb{C}\setminus 2P } \frac{|f(y)|}{\left|z_0-y\right|^2} d \mu(y).
\end{aligned}
$$
Therefore, we obtain
$$
\begin{aligned}
&\frac{1}{w\left(P\right)^k} \cdot \int_{P}\left|\left(S f_2\right)(z)\right|^p w(z) d \mu(z) \leq \\
& (3+2\sqrt{2})^p \cdot w\left(P\right)^{1-k} \cdot\left(\int_{\mathbb{C}\setminus 2P } \frac{|f(y)|}{\left|z_0-y\right|^2} d \mu(y)\right)^p.
\end{aligned}
$$
By Hölder's inequality and $w \in A_p$, we obtain
\begingroup
\allowdisplaybreaks
\begin{align*}
& \quad \int_{\mathbb{C}\setminus 2P } \frac{|f(y)|}{\left|z_0-y\right|^2} d \mu(y)=\sum_{j=1}^{\infty} \int_{ 2^{j+1}P \setminus 2^j P } \frac{|f(y)|}{\left|z_0-y\right|^2} d \mu(y) \leq \\
& \quad \sum_{j=1}^{\infty} \frac{1}{4^j \cdot r^2} \cdot \int_{2^{j+1} P}|f(y)| d \mu(y) \leq \\
& \sum_{j=1}^{\infty} \frac{1}{4^j \cdot r^2} \left(\int_{2^{j+1} P}|f(y)|^p w(y) d\mu(y)\right)^\frac{1}{p}\left(\int_{2^{j+1} P} w(y)^{-\frac{1}{p-1}} d \mu(y)\right)^{\frac{p-1}{p}} \le \\
& \sum_{j=1}^{\infty} \frac{1}{4^j \cdot r^2} \cdot[w]_{A_p}^{\frac{1}{p}} \cdot \mu\left(2^{j+1} P\right) \cdot \frac{1}{w^{\frac{1-k}{p}}\left(2^{j+1} P\right)}\|f\|_{M_\lambda, p, w} \leqslant \\
& 16\cdot[w]_{A_p}^{\frac{1}{p}}\cdot\|f\|_{M_\lambda, p, w} \cdot \sum_{j=1}^{\infty} \frac{1}{w\left(2^{j+1} P\right)^{\frac{1-k}{p}}}.
\end{align*}
\endgroup
Using Lemma 2, we get
$$
\begin{aligned}
& \left(\int_{\mathbb{C}\setminus 2P } \frac{|f(y)|}{\left|z_0-y\right|^2} d \mu(y)\right)^p w\left(P\right)^{1-k} \leqslant \\
& 16^p \cdot [w]_{A_p} \cdot \|f\|_{M_\lambda,p,w}^p \cdot\left(\sum_{j=1}^{\infty} \frac{w\left(P\right)^{\frac{1-k}{p}}}{w\left(2^{j+1} P\right)^{\frac{1-k}{p}}}\right)^p \le \\
  &  16^p \cdot [w]_{A_p} \cdot \frac{1}{ \left(\left(D_1^{\frac{1-k}{p}}\right)^2-D_1^{\frac{1-k}{p}}\right)^p} \cdot \|f\|^p_{M_{\lambda, p, w}}.
\end{aligned}
$$
Combining the estimates for $I_1$ and $I_2$, and taking the supremum over $P$ proves $S f \in M_{\lambda, p, w}$. Additionally, it follows from \cite{komori} that $Mf\in M_{\lambda,p,w}$. Fix $m\in \mathbb{Z_{C}}$ and $n\in \mathbb{N}\cup \{0\}$. Raise both sides of (\ref{2.5}) to the $p$th power, multiply by $w(z)$, and integrate over $P(j,\frac{1}{4})$. Summing over $j\in S_{m,n}$ gives the following estimate:
 $$
 \begin{aligned}
 &\sum_{j\in S_{m,n}} |(B_d h)_{j}|^p  w_{j} \le \\
 & 4  \sum_{j\in S_{m,n}} \int_{P(j,\frac{1}{4})}  \left((Sf)(z)+3076(Mf)(z)\right)^pw(z)d\mu(z)\le \\
 & 4 \int_{P(m,n+\frac{1}{2})}  \left((Sf)(z)+3076(Mf)(z)\right)^pw(z)d\mu(z).
\end{aligned}
$$
Therefore,
$$
 \begin{aligned}
 &\left(\sum_{j\in S_{m,n}} |(B_d h)_{j}|^p  w_{j}\right)^\frac{1}{p} \le \\
 & 4^\frac{1}{p} \left(\int_{P(m,n+\frac{1}{2})}  \left((Sf)(z)+3076(Mf)(z)\right)^pw(z)d\mu(z)\right)^\frac{1}{p}.
\end{aligned}
$$
On the other hand, 
\[ \sum_{j\in S_{m,n}} w_{j} = \sum_{j\in S_{m,n}} \int_{P(j,\frac{1}{2})} w(z) d\mu(z) = \int_{P(m,n+\frac{1}{2})} w(z) d\mu(z).\]
Then
$$
\begin{aligned}
&\frac{ \left(\sum_{j\in S_{m,n}} |(B_d h)_{j}|^p \cdot w_{j}\right)^\frac{1}{p} }{  \left(\sum_{j\in S_{m,n}} w_{j}\right)^\lambda } \leq \\
& \frac{ 4^\frac{1}{p} \left(\int_{P(m,n+\frac{1}{2})}  \left((Sf)(z)+3076(Mf)(z)\right)^pw(z)d\mu(z)\right)^\frac{1}{p} }{ \left(\int_{P(m,n+\frac{1}{2})} w(z) d\mu(z)\right)^\lambda }\le \\
& 4^\frac{1}{p}\left(\| Sf +3076 Mf\|_{M_{\lambda,p,w}}\right) \le \\
& 4^\frac{1}{p}\left(\| Sf\|_{M_{\lambda,p,w}} +3076\cdot \|Mf\|_{M_{\lambda,p,w}}\right)\le \\
& 4^\frac{1}{p}\left(\| S\|_{{M_{\lambda,p,w}}\to{M_{\lambda,p,w}} } +3076\cdot\| M\|_{{M_{\lambda,p,w}}\to {M_{\lambda,p,w}} }\right)\cdot \| f\|_{M_{\lambda,p,w}}
\end{aligned}
$$
It follows from (\ref{3}) that
$$
\begin{aligned}
&\frac{ \left(\sum_{j\in S_{m,n}} |(B_d h)_{j}|^p \cdot w_{j}\right)^\frac{1}{p} }{  \left(\sum_{j\in S_{m,n}} w_{j}\right)^\lambda } \leq \\
& q\cdot \max\left\{ 4^{\lambda-\frac{1}{p}+1} D^{2\lambda} ; 4^{\frac{1}{p}+1} d^\lambda \right\} \cdot \|h\|_{m_{\lambda,p,w}}<\infty
\end{aligned}
$$
where 
\begin{equation*}
q:=4^\frac{1}{p}\left(\| S\|_{{M_{\lambda,p,w}}\to{M_{\lambda,p,w}} } +3076\cdot\| M\|_{{M_{\lambda,p,w}}\to {M_{\lambda,p,w}} }\right).
\end{equation*}
Taking the supremum over $m\in \mathbb{Z_{C}}$ and $n\in \mathbb{N}\cup\{0\}$ completes the proof of Theorem 2. 
\end{proof}
\newpage
\renewcommand{\refname}{\centering References}

\bibliographystyle{mathrefs}
\bibliography{references}

\end{document}